\documentclass[12pt,reqno]{amsart}
\usepackage{amsmath, amssymb}
\usepackage{geometry}
\usepackage{url}

\usepackage [english]{babel}
\usepackage [autostyle, english = american]{csquotes}
\MakeOuterQuote{"}
\begin{document}
	\theoremstyle{plain}
	\newtheorem{thm}{Theorem}[section]
	\newtheorem{theorem}[thm]{Theorem}
	\newtheorem*{thm2}{Theorem 2}
	\newtheorem{lemma}[thm]{Lemma}
	\newtheorem{prop}[thm]{Proposition}
	\newtheorem{proposition}[thm]{Proposition}
	\newtheorem{assumption}[thm]{Assumption}
	\newtheorem{conjecture}[thm]{Conjecture}
	\theoremstyle{definition}
	\newtheorem{notations}[thm]{Notations}
	\newtheorem{corollary}[thm]{Corollary}
	\newtheorem{notation}[thm]{Notation}
	\newtheorem{remark}[thm]{Remark}
	\newtheorem{definition}[thm]{Definition}
	\newtheorem{example}[thm]{Example}
	\newtheorem{claim}[thm]{Claim}
	\newtheorem{Ackn}[thm]{Acknowledgement} 
	\numberwithin{equation}{section}
	\newcounter{elno}                \newcommand{\mc}{\mathcal}
	\newcommand{\mb}{\mathbb}
	\newcommand{\surj}{\twoheadrightarrow}
	\newcommand{\inj}{\hookrightarrow} \newcommand{\zar}{{\rm zar}}
	\newcommand{\an}{{\rm an}} \newcommand{\red}{{\rm red}}
	\newcommand{\Rank}{{\rm rk}} \newcommand{\codim}{{\rm codim}}
	\newcommand{\rank}{{\rm rank}} \newcommand{\Ker}{{\rm Ker \ }}
	\newcommand{\Pic}{{\rm Pic}} \newcommand{\Div}{{\rm Div}}
	\newcommand{\Hom}{{\rm Hom}} \newcommand{\im}{{\rm im}}
	\newcommand{\Spec}{{\rm Spec \,}} \newcommand{\Sing}{{\rm Sing}}
	\newcommand{\sing}{{\rm sing}} \newcommand{\reg}{{\rm reg}}
	\newcommand{\Char}{{\rm char}} \newcommand{\Tr}{{\rm Tr}}
	\newcommand{\Gal}{{\rm Gal}} \newcommand{\Min}{{\rm Min \ }}
	\newcommand{\Max}{{\rm Max \ }} \newcommand{\Alb}{{\rm Alb}\,}
	\newcommand{\GL}{{\rm GL}\,} 
	\newcommand{\ie}{{\it i.e.\/},\ } \newcommand{\niso}{\not\cong}
	\newcommand{\nin}{\not\in}
	\newcommand{\soplus}[1]{\stackrel{#1}{\oplus}}
	\newcommand{\by}[1]{\stackrel{#1}{\rightarrow}}
	\newcommand{\overbar}[1]{\mkern 1.5mu\overline{\mkern-1.5mu#1\mkern-1.5mu}\mkern 1.5mu}

	\newcommand{\longby}[1]{\stackrel{#1}{\longrightarrow}}
	\newcommand{\vlongby}[1]{\stackrel{#1}{\mbox{\large{$\longrightarrow$}}}}
	\newcommand{\ldownarrow}{\mbox{\Large{\Large{$\downarrow$}}}}
	\newcommand{\lsearrow}{\mbox{\Large{$\searrow$}}}
	\renewcommand{\d}{\stackrel{\mbox{\scriptsize{$\bullet$}}}{}}
	\newcommand{\dlog}{{\rm dlog}\,} 
	\newcommand{\longto}{\longrightarrow}
	\newcommand{\vlongto}{\mbox{{\Large{$\longto$}}}}
	\newcommand{\limdir}[1]{{\displaystyle{\mathop{\rm lim}_{\buildrel\longrightarrow\over{#1}}}}\,}
	\newcommand{\liminv}[1]{{\displaystyle{\mathop{\rm lim}_{\buildrel\longleftarrow\over{#1}}}}\,}
	\newcommand{\norm}[1]{\mbox{$\parallel{#1}\parallel$}}
		\newcommand{\into}{\hookrightarrow} \newcommand{\image}{{\rm image}\,}
		\newcommand{\Lie}{{\rm Lie}\,} 
		\newcommand{\CM}{\rm CM}
		\newcommand{\sext}{\mbox{${\mathcal E}xt\,$}} 
		\newcommand{\shom}{\mbox{${\mathcal H}om\,$}} 
		\newcommand{\coker}{{\rm coker}\,} 
		\newcommand{\sm}{{\rm sm}}
		\newcommand{\tensor}{\otimes}
		\renewcommand{\iff}{\mbox{ $\Longleftrightarrow$ }}
		\newcommand{\supp}{{\rm supp}\,}
		\newcommand{\ext}[1]{\stackrel{#1}{\wedge}}
		\newcommand{\onto}{\mbox{$\,\>>>\hspace{-.5cm}\to\hspace{.15cm}$}}
		\newcommand{\propsubset} {\mbox{$\textstyle{
					\subseteq_{\kern-5pt\raise-1pt\hbox{\mbox{\tiny{$/$}}}}}$}}
		\newcommand{\sA}{{\mathcal A}}
		\newcommand{\sB}{{\mathcal B}} \newcommand{\sC}{{\mathcal C}}
		\newcommand{\sD}{{\mathcal D}} \newcommand{\sE}{{\mathcal E}}
		\newcommand{\sF}{{\mathcal F}} \newcommand{\sG}{{\mathcal G}}
		\newcommand{\sH}{{\mathcal H}} \newcommand{\sI}{{\mathcal I}}
		\newcommand{\sJ}{{\mathcal J}} \newcommand{\sK}{{\mathcal K}}
		\newcommand{\sL}{{\mathcal L}} \newcommand{\sM}{{\mathcal M}}
		
		\newcommand{\sN}{{\mathcal N}} \newcommand{\sO}{{\mathcal O}}
		\newcommand{\sP}{{\mathcal P}} \newcommand{\sQ}{{\mathcal Q}}
		\newcommand{\sR}{{\mathcal R}} \newcommand{\sS}{{\mathcal S}}
		\newcommand{\sT}{{\mathcal T}} \newcommand{\sU}{{\mathcal U}}
		\newcommand{\sV}{{\mathcal V}} \newcommand{\sW}{{\mathcal W}}
		\newcommand{\sX}{{\mathcal X}} \newcommand{\sY}{{\mathcal Y}}
		\newcommand{\sZ}{{\mathcal Z}} \newcommand{\ccL}{\sL}
		\newcommand{\A}{{\mathbb A}} \newcommand{\B}{{\mathbb
				B}} \newcommand{\C}{{\mathbb C}} \newcommand{\D}{{\mathbb D}}
		\newcommand{\E}{{\mathbb E}} \newcommand{\F}{{\mathbb F}}
		\newcommand{\G}{{\mathbb G}} \newcommand{\HH}{{\mathbb H}}
		\newcommand{\I}{{\mathbb I}} \newcommand{\J}{{\mathbb J}}
		\newcommand{\M}{{\mathbb M}} \newcommand{\N}{{\mathbb N}}
		\renewcommand{\P}{{\mathbb P}} \newcommand{\Q}{{\mathbb Q}}
		
		\newcommand{\R}{{\mathbb R}} \newcommand{\T}{{\mathbb T}}
		\newcommand{\Z}{{\mathbb Z}}
		\makeatother

		\title[Some classes of generalized nakajima groups]{generalized Nakajima groups arising from abelian bireflection groups and transvection groups of nilpotence class $\leq 2$}

		\author{Harshit Jain, Mandira Mondal}
        \address{IIT Jodhpur, Karwar, Rajasthan 342037, India}
        \email{p23ma0008@iitj.ac.in}

        \address{University of Hyderabad, Telangana 500046, India}
        \email{mandirammath@gmail.com, mandira@uohyd.ac.in}
		\thanks{MM thanks Department of Science and Technology, Government of India for the grant DST/INSPIRE/04/2021/001549}
\maketitle
\begin{abstract} A class of modular representations of $p$-groups, called the generalized Nakajima groups, was introduced in \cite{KumminiMondalHilbIdeals2022},  for which the Shank-Wehlau conjecture and the Derksen-Kemper conjecture for the Hilbert ideal hold. We show that abelian transvection groups and certain classes of abelian $p$-groups generated by bireflections are generalized Nakajima groups. We also prove that a subclass of transvection groups of nilpotence class $\leq 2$ are generalized Nakajima groups.   
\end{abstract}

\section{Introduction}
Let $G \subseteq GL(V)$ be a finite group, where $V$ is a finite-dimensional vector space over a field $K$. The action of $G$ on $V$ induces an action on $V^*$ and extends to an action on $S:=$ the symmetric algebra of $V^*$, by graded $K$-algebra automorphisms. The ring of invariants of the action is denoted by $S^G$. The Hilbert ideal $\mathfrak{h}_{G,S}$ for the action is the $S$-ideal generated by all invariants of positive degree.

 If $|G|\neq 0$ in $K$, i.e., in the non-modular situation, it is known that $S^G$ is a polynomial ring if and only if $G$ is generated by pseudo-reflections, (recall that an element $g\in G$ is a pseudo-reflection if it fixes a subspace of $V$ of codimension $1$ pointwise).
However, in the modular situation, i.e., when characteristic of $K$ is $p>0$ and $p$ divides $|G|$, this characterisation fails. It still remains true that if $S^G$ is a polynomial ring then $G$ is generated by pseudo-reflections, but the converse does not hold any more, see example \cite[Example 3.9.6]{DerksenKemperComputationalInvariantThy2ed2015} for a class of counterexamples. In this context the conjecture by Shank and Wehlau \cite{ShankWehlauTransferModular1999}, reformulated by Broer \cite{BroerDirectSummandProperty2005} states that if $G$ is a $p$-group and the invariant ring $S^G$ is a direct summand of $S$, then it is a polynomial ring. The Shank-Wehlau-Broer conjecture is found to be true in many cases, as shown in \cite{BroerInvThyAbelianTransvGps2010}, \cite{ShankWehlauTransferModular1999}, \cite{KumminiMondalHilbIdeals2022}, \cite{KumminiMondalSWB24}, \cite{BraunPolynomialringofInvariants2022} etc. In \cite{KumminiMondalHilbIdeals2022}, the authors introduced a class of representations of $p$-groups, called generalized Nakajima groups (see definition below), for which the Shank-Wehlau-Broer conjecture holds. More generally, it was shown that the Hilbert ideals for the action of these groups are complete intersection and can be generated by invariants of degree $\leq |G|$. The degree bound on the generators of the Hilbert ideal $\mathfrak{h}_{G,S}$ is conjectured by Derksen and Kemper \cite[Conjecture 3.2.6(b)]{DerksenKemperComputationalInvariantThy2ed2015}. In the non-modular case, the Hilbert ideal is always generated by elements of degree $\leq |G|$. In the modular situation, it is known for a few particular cases.

Suppose the characteristic of $K$ is $p>0$ and $G\subseteq GL(V)$ is a $p$-group. There exists a basis $\mathcal{B}$ of $V^*$ such that for every element $g\in G$, the matrix of $g$ with respect to $\mathcal{B}$ (denoted by $[g]_{\mathcal{B}} $) is an upper triangular unipotent matrix \cite[Proposition 4.0.2]{CampbellWehlauModularInvThy11}. We call such a basis a triangulating basis.
For a triangulating basis $\mathcal{B} = \{x_1, \ldots, x_n\}\subseteq V^*$, recall that $\beta_g~(\textnormal{to be precise~} \beta_g(\mathcal{B})):= \max\{j \mid x_j \text{ appears in } gx_i-x_i \text{ for some } i\}$, for any $g\in G$.

A $p$-group $G\subseteq GL(V)$ is called a generalized Nakajima group \cite[Definition 1.1]{KumminiMondalHilbIdeals2022} if there exists an ordered triangulating basis $\mathcal{B} = \{x_1, \ldots, x_n\} \subset V^* $ and a sequence of positive integers $1 \leq i_0 < i_1 < \cdots < i_r \leq n$, such that $G$ is generated by the set $G_1\cup G_2 \cup \cdots \cup G_r$ as a group where the subgroup $G_k~ (k=1,\ldots,r)$ of $G$ is generated by $$\{g \in G \mid \text{ if } gx_i \neq x_i \text{ then } i_{k-1} <i \leq i_k \text{ and } \beta_g \leq i_{k-1}\}.$$
 We will often denote the subgroup $G_k$ by $G_{(i_{k-1}, i_k)}$.  
The Hilbert ideal for the action of a generalized Nakajima group can be generated by a set of homogeneous invariants $\{f_1, \ldots, f_n\}$ such that $\deg(f_j) \leq |G|$ for $j=1,\ldots,n$ \cite[Theorem 1.2]{KumminiMondalHilbIdeals2022}.

The class of generalized Nakajima groups contains the Nakajima groups as a proper subset. It also contains the well-known Stong's example, representations of dimension $2$ and the counterexamples in \cite[Example 3.9.6]{DerksenKemperComputationalInvariantThy2ed2015}. The generalized Nakajima groups need not necessarily be generated by pseudo-reflections; and they are closed under taking direct sum of representations.

In Section 3, we show that abelian transvection groups and abelian bi-reflection groups satisfying Assumption \ref{assumption:abelianbireflectiongroup} are generalized Nakajima groups. We also give examples to show that if the group fails to satisfy either of the conditions of Assumption \ref{assumption:abelianbireflectiongroup}, then it may not be a generalized Nakajima group. In Section $4$, we show a subclass (which contains the Extraspecial $p$-groups as a proper subset) of transvection groups of nilpotence class $\leq 2$ are generalized Nakajima groups. We also give a description of the Hilbert ideal relative to the subspace $V^G$ for the action of these groups. However not all transvection groups of class $2$ are generalized Nakajima groups (see Example \ref{example:notgNakNilpotenceClass2}).

\subsection*{Acknowledgements}{The computer algebra systems \cite{sagemath} and \cite{Singular} provided valuable assistance in studying examples.
\section{Preliminaries}
    An element $g\in G$ is called a pseudo-reflection if $g\neq 1$ and it fixes a subspace $V^g$ (called the reflecting hyperplane of $g$) of co-dimension $1$ point-wise.  For a pseudo-reflection $g$, there exists a vector $v_g\in V$ such that for each $v\in V$, $g(v)-v =\lambda_v v_g$ for unique $\lambda_v\in K$. Fix a linear form $l_g\in V^*$ such that $V^g=\{v\in V\mid l_g(v)=0\}$. For any $f\in K[V]$, there is a unique $\Delta_g(f) \in K[V]$ such
\[
g(f)-f = \Delta_g(f)l_g.
\]
Note that $g$ is a transvection i.e. it is non-diagonalisable if and only if $\Delta_g(l_g)=0$. A transvection occurs only in a modular representation, whereas any unipotent pseudo-reflection is a transvection. A group generated by pseudo-reflections (transvections) is called a pseudo-reflection (transvection) group.

    An element $g\in G$ is called a bi-reflection if $g\neq 1$ and it fixes a subspace  of $V$ of co-dimension less than or equal to $2$.  Let $g \in G$ be a pure bi-reflection, i.e., the subspace $V^g$, fixed by $g$ is of co-dimension $2$. Let $\{v_1, v_2, \ldots, v_n\}$ be a basis of $V$ such that $\{v_1, v_2, \ldots, v_{n-2}\}$ form a basis of $V^g$. For $v = \sum_{i=1}^n \alpha_i v_i \in V,$ we have $g(v)-v = g(\sum_{i=1}^n \alpha_i v_i)- \sum_{i=1}^n \alpha_i v_i= \alpha_{n-1}(g(v_{n-1})-v_{n-1}) + \alpha_{n}(g(v_{n})-v_{n})$. Hence there exist vectors $v_g:=g(v_{n-1})-v_{n-1}$ and $v_g':=g(v_{n})-v_{n}\in V$ such that 
\begin{eqnarray*}
g(v)-v = \lambda_g(v)v_g + \lambda_g'(v)v_g', \text{~for fixed~} \lambda_g(v), \lambda_g'(v)\in K. 
\end{eqnarray*}
Fix linear forms $l_g, l_g'\in V^*$ such that $V^g=\{v\in V\mid l_g(v)=l_g'(v)=0\}$. For $x\in V^*$, there exist $\Delta_g(x)$ and $\Delta_g'(x)\in K$ such that 
\begin{eqnarray}\label{equation:lgandlprimeg}
g(x) - x = \Delta_g(x)l_g + \Delta_g'(x)l_g'.\end{eqnarray}

Now suppose $g$ is a unipotent element and $\mathcal{B}=\{y_1,\ldots,y_n\}$ is an ordered basis of $V^*$ such that $h=[g]_{\mathcal{B}}$ is upper triangular with $1$ on the diagonal, and suppose $\Phi\in GL(V^*)$ is the linear automorphism that facilitates the change of basis. For any $x\in V^*$, define $\beta(x)=\max \{i\mid y_i \textnormal{~appears in~} x \textnormal {~with nonzero coefficient}\}$. Interchanging $l_g$ and $l_g'$, and replacing $l_g$ by $l_g-c\,l_g'$ for a suitable $c\in K$, if necessary, we may assume $\beta (\Phi^{-1}(l_g))< \beta (\Phi^{-1}(l_g'))$. Applying $\Phi^{-1}$ to equation (\ref{equation:lgandlprimeg}), we get 

\begin{eqnarray}\label{equation:afterchangeofbasis}
h \Phi^{-1}(x) - \Phi^{-1}(x) = \Delta_g(x)\Phi^{-1}(l_g) + \Delta_g'(x)\Phi^{-1}(l_g').
\end{eqnarray}
Since $\beta(h \Phi^{-1}(l_g) - \Phi^{-1}(l_g))<\beta(\Phi^{-1}(l_g))< \beta(\Phi^{-1}(l_g'))$, from (\ref{equation:afterchangeofbasis}), we conclude that $\Delta_g(l_g)=\Delta_g'(l_g)=0$, implying that $l_g$ is fixed by $g$. The linear form $l_g'$ need not be fixed by $g$, as shown in Example \ref{example:lprimegnotfixed}. We fix the convention that for any pure bi-reflection $g\in G$, the linear form $l_g$ will necessarily be chosen to be in $(V^*)^g$, whereas $l_g'$ may or may not be in $(V^*)^g$. A group is called a bi-reflection group if it is generated by bi-reflections.

\begin{notation}
        Let $\sigma, \tau \in G$ be two unipotent bi-reflections with $l_{\sigma}, l_{\sigma}'$ and $l_{\tau}, l_{\tau}'$ linear forms defining their fixed planes, respectively. Define $V_{\sigma,\tau} := \langle l_{\sigma}, l_{\sigma}', l_{\tau}, l_{\tau}' \rangle \subseteq V^{*}$. Clearly $2\leq \dim (V_{\sigma, \tau})\leq 4$ for all pure bi-reflections $\sigma, \tau\in G$. If $\sigma$ is a pseudo-reflection and $\tau$ is a pure bi-reflection, we set $V_{\sigma,\tau} := \langle l_{\sigma}, l_{\tau}, l_{\tau}' \rangle \subseteq V^{*}$.
\end{notation}

\begin{assumption}\label{assumption:abelianbireflectiongroup}
    Let $G \subseteq GL(V)$ be a unipotent bi-reflection group with a generating set $\mathcal{P}$ such that    \begin{enumerate}
        \item For all pure bi-reflections $g\in \mathcal{P}$, the linear form  $l_{g}'\in (V^*)^g$.
                 \item $\dim(V_{g, h})=2 \text{ or } 4$ for all pure-bireflections $g, h\in \mathcal{P}$.
    \end{enumerate}
\end{assumption}

Now we focus our attention on the groups $G\subseteq GL(V)$ of nilpotence class $\leq 2$, generated by transvections. Note that a transvection on $V^*$ can be written as $t_{x,u}$ with $x\in V^*, u\in V$ and $u(x)=0$ as follows: $t_{x,u}(y)=y+u(y)x$ for $y\in V^*$ (here we naturally identify $(V^*)^*$ with $V$). Note that $t_{x,u}^{-1}=t_{-x,u}$. If $g$ is a transvection discussed as in the beginning of this section, then $g=t_{l_g, \Delta_g}$.

Let $t_{x,u}\in G$ with $x\in (V^*)^G$. Then for any $t_{y, w}\in G$, we must have $t_{y, w}(x)=x\implies w(x)=0$. Similarly let $t_{y, w}\in G$ with $w\in V^G$. For any $t_{x, u}\in G$ we must have $t_{x, u}(w)=w$, i.e. $w\circ t_{x, u}^{-1}(f)=w(f)$ for all $f\in V^*\implies w(x)=0$.

A transvection group $G \subseteq GL(V)$  is of nilpotent of class $\leq 2$ if and only if there exists a minimal generating set of transvections of the form $\{t_{x_i, u_i}, t_{y_j, w_j}\mid i=1,\ldots, r, j=1,\ldots,s\}$ with $x_i\in (V^*)^G$,  $w_j\in V^G$, for all $i, j$  \cite[Section 5]{FleischmannUnipotentTransvectionGp2014}. For such a generating set we have $u_i(x_k)=w_j(x_k)=w_j(y_l)=0$ for all $i, k=1,\ldots, r$ and for all $ j, l=1,\ldots, s$.
 
  Let $G \subseteq GL(V)$ be an extraspecial group generated by transvections (recall that an extraspecial group $G$ is a $p$-group of nilpotence class $2$, for which $Z(G)=G'$ is the cyclic group of order $p$). Then there exists a minimal generating set of transvections of the form $\{t_{x, u_i}, t_{y_i, w}\mid i=1,\ldots, m\}$ with $x\in (V^*)^G$, $w\in V^G$, and $u_i(y_j)=\delta_{ij}$,  $\forall i= 1, \ldots, m \leq n-2.$
Moreover there is an ordered basis $\mathcal{B} := \{x, y_1, \ldots, y_m, z_{m+2}, \ldots, z_{n}\}$ of $V^*$ such that
 $(V^*)^G = K\langle x, z_{m+3}, \ldots, z_n \rangle$ and $z_{m+2}\in (V^*)^{t_{x, u_i}}~~\forall i= 1, \ldots, m$ \cite[Proposition 4.1]{FleischmannUnipotentTransvectionGp2014}. We see that $G$ is a generalized Nakajima group with respect to the above basis and the  sequence $(1, m+1,m+2)$ with $ t_{x, u_i} \in G_{(1, m+1)}$ and $t_{y_i,w}\in G_{(m+1,m+2)}$ for all $ i=1,\ldots,m$.

\section{Abelian transvection and bireflection groups}
\begin{theorem}\label{theorem:abeliantransvectiongroupsaregNak}
Let $G$ be an abelian transvection group. Then $G$ is a generalized Nakajima group.
\end{theorem}
\begin{proof}
Let $G$ be generated by transvections $g_1,\ldots,g_r$ whose reflecting hyperplanes are defined by linear forms $l_{1},\ldots,l_{r}$. From the proof of \cite[Proposition 3.1]{BroerInvThyAbelianTransvGps2010}, we see that $l_1,\ldots, l_r\in (V^*)^G$. By the proof of \cite[Proposition 4.0.2]{CampbellWehlauModularInvThy11}, we can choose a basis of $(V^*)^G$ and extend it to a triangulating basis $\mathcal{B}$ of $V^*$ for the action of $G$. Clearly for the basis $\mathcal{B}$, $\beta_{g_i}\leq \dim((V^*)^G)$ for all $i=1,\ldots, r$. Thus, $G$ is a generalized Nakajima group with respect to the basis $\mathcal{B}$ and the sequence $(\dim((V^*)^G),n)$.\end{proof}
\begin{proposition}
    Let $G \leq GL(V)$ be an abelian bi-reflection group with a generating set satisfying Assumption \ref{assumption:abelianbireflectiongroup}, then $G$ is a generalized Nakajima group.\end{proposition}
\begin{proof}
    Let $\sigma$ and $\tau$ be two elements in a generating set of $G$ consisting of bi-reflections which satisfies Assumption \ref{assumption:abelianbireflectiongroup}. There are three possibilities.\\
  
\noindent  Case 1: Both $\sigma$ and $\tau$ are pseudo-reflections with their reflecting hyperplanes defined by the linear forms $l_\sigma$ and $l_\tau$ respectively. Then $l_\sigma\in (V^*)^\tau$ by \cite[Proposition 3.1]{BroerInvThyAbelianTransvGps2010}.\\
  
\noindent  Case 2: Both $\sigma, \tau\in \mathcal{P}$ are pure bi-reflections. Let $z \in V^*$ be any linear form. We have 
\[
\sigma(z) = z + \Delta_\sigma(z)l_\sigma + \Delta_\sigma'(z)l_\sigma'~\textnormal{and}~
\tau(z) = z + \Delta_\tau(z)l_\tau + \Delta_\tau'(z)l_\tau'.
\]
Now,
\begin{align*}
    \sigma(\tau(z)) &= \sigma(z + \Delta_\tau(z)l_\tau + \Delta_\tau'(z)l_\tau') \\
    &= z + \Delta_\sigma(z)l_\sigma + \Delta_\sigma'(z)l_\sigma' +  \Delta_\tau(z)l_\tau + \Delta_\tau(z)\Delta_\sigma(l_\tau)l_\sigma \\
    & \hspace{0.4cm}+ \Delta_\tau(z)\Delta_\sigma'(l_\tau)l_\sigma' + \Delta_\tau'(z)l_\tau' + \Delta_\tau'(z)\Delta_\sigma(l_\tau')l_\sigma + \Delta_\tau'(z)\Delta_\sigma'(l_\tau')l_\sigma',
\end{align*}
\begin{align*}
    \tau(\sigma(z)) &= \tau(z + \Delta_\sigma(z)l_\sigma + \Delta_\sigma'(z)l_\sigma') \\
    & = z + \Delta_\tau(z)l_\tau + \Delta_\tau'(z)l_\tau' + \Delta_\sigma(z)l_\sigma + \Delta_\sigma(z)\Delta_\tau(l_\sigma)l_\tau \\
    & \hspace{0.4cm}+ \Delta_\sigma(z)\Delta_\tau'(l_\sigma)l_\tau' + \Delta_\sigma'(z)l_\sigma' + \Delta_\sigma'(z)\Delta_\tau(l_\sigma')l_\tau + \Delta_\sigma'(z)\Delta_\tau'(l_\sigma')l_\tau'.
\end{align*}
Since $G$ is an abelian group, equating $\sigma(\tau(z))$ with  $\tau(\sigma(z))$, we get 
\begin{multline}\label{eq1}
    (\Delta_\tau(z)\Delta_\sigma(l_\tau) + \Delta_\tau'(z)\Delta_\sigma(l_\tau'))l_\sigma + (\Delta_\tau(z)\Delta_\sigma'(l_\tau) + \Delta_\tau'(z)\Delta_\sigma'(l_\tau'))l_\sigma' \\
= (\Delta_\sigma(z)\Delta_\tau(l_\sigma)+\Delta_\sigma'(z)\Delta_\tau(l_\sigma'))l_\tau + (\Delta_\sigma(z)\Delta_\tau'(l_\sigma) + \Delta_\sigma'(z)\Delta_\tau'(l_\sigma'))l_\tau'.
\end{multline}
If $\dim(V_{\sigma, \tau}) = 2$, then $K\langle l_\sigma, l_\sigma'\rangle = K\langle l_\tau, l_\tau'\rangle\subseteq (V^*)^\tau$ by Assumption \ref{assumption:abelianbireflectiongroup}(1), so $\tau$ fixes $l_\sigma$ and $l_\sigma'$. If $\dim(V_{\sigma, \tau}) = 4$ then 
\begin{multline}\label{eq2}
\hspace{1.3cm}\Delta_\tau(z)\Delta_\sigma(l_\tau) + \Delta_\tau'(z)\Delta_\sigma(l_\tau') = 0, \hspace{0.5cm}\Delta_\tau(z)\Delta_\sigma'(l_\tau) + \Delta_\tau'(z)\Delta_\sigma'(l_\tau') = 0,\\
\Delta_\sigma(z)\Delta_\tau(l_\sigma)+\Delta_\sigma'(z)\Delta_\tau(l_\sigma') = 0, \hspace{0.5cm}\Delta_\sigma(z)\Delta_\tau'(l_\sigma) + \Delta_\sigma'(z)\Delta_\tau'(l_\sigma') = 0.
\end{multline}

\noindent Since $\sigma$ is a pure bi-reflection, we can find $z \in V^*$ such that $\Delta_\sigma(z) \neq 0$ but $\Delta_\sigma'(z) =0$. From the third and fourth equations of (\ref{eq2}) we get $\Delta_\tau(l_\sigma)=0$, $\Delta_\tau'(l_\sigma)=0$. Similarly, we can find a $z \in V^*$ such that $\Delta_\sigma(z) = 0$ but $\Delta_\sigma'(z) \neq 0$ to conclude $\Delta_\tau(l_\sigma') = 0$ and $\Delta_\tau'(l_\sigma') = 0$. So $\tau$ fixes $l_\sigma$ and $l_\sigma'$.\\

\noindent Case 3: Let $\sigma$ be a pseudo-reflection and $\tau$ be a pure bi-reflection. Then we get the modified version of equation
(\ref{eq1}) as follows:
\begin{eqnarray}\label{eq1a}
    (\Delta_\tau(z)\Delta_\sigma(l_\tau) + \Delta_\tau'(z)\Delta_\sigma(l_\tau'))l_\sigma
= \Delta_\sigma(z)\Delta_\tau(l_\sigma)l_\tau + \Delta_\sigma(z)\Delta_\tau'(l_\sigma)l_\tau'.
\end{eqnarray}
If $\dim(V_{\sigma, \tau})=2$, then $l_\sigma\in K\langle l_\tau, l_\tau'\rangle\subseteq (V^*)^\tau$. Hence $\Delta_\tau(l_\sigma)=0$, $\Delta_\tau'(l_\sigma)=0$ and we get $\Delta_\tau(z)\Delta_\sigma(l_\tau) + \Delta_\tau'(z)\Delta_\sigma(l_\tau')=0$ for any $z\in V^*$. Since $\tau$ is a pure bi-reflection we conclude, as before $\Delta_\sigma(l_\tau)=\Delta_\sigma(l_\tau')=0$. Hence $\sigma$ fixes both $l_\tau$ and $l_\tau'$. If $\dim(V_{\sigma, \tau})=3$, then we have, for any $z\in V^*$,
\begin{eqnarray}\label{eq2a}
\Delta_\tau(z)\Delta_\sigma(l_\tau) + \Delta_\tau'(z)\Delta_\sigma(l_\tau') = 0, ~~\Delta_\sigma(z)\Delta_\tau(l_\sigma)=0, ~~\Delta_\sigma(z)\Delta_\tau'(l_\sigma)=0.
\end{eqnarray}
We conclude, as before, $\Delta_\sigma(l_\tau)=\Delta_\sigma(l_\tau')=\Delta_\tau(l_\sigma)=\Delta_\tau'(l_\sigma)=0.$ Hence $\tau$ fixes $l_\sigma$ and $\sigma$ fixes $l_\tau$ and $l_\tau'$. Hence in all these cases, we see the linear forms defining the fixed subspaces of the bi-reflections in $\mathcal{P}$ are in $(V^*)^G$. Now we can choose a basis of $(V^*)^G$ and extend it to a triangulating basis for the action of $G$ on $V^*$. Clearly $\beta_\sigma\leq \dim((V^*)^G)$ for all $\sigma\in \mathcal{P}$. Hence $G$ is a generalized Nakajima group with respect to this basis and the sequence
$(\dim((V^*)^G),n)$.\end{proof}

If we relax any of the conditions of Assumption \ref{assumption:abelianbireflectiongroup}, the group may not remain a generalized Nakajima group, as shown in the following examples.
\begin{example}\label{example:lprimegnotfixed}
    Let $K=\mathbb{F}_2$ and $V = \mathbb{F}_2^3$. The group $G = \langle \sigma \rangle$ acts on $K[x_1,x_2,x_3]$ as follows: $\sigma(x_1)=x_1$, $\sigma(x_2)= x_1+x_2$ and $\sigma(x_3)=x_3+x_2$. Here $\sigma$ is a bi-reflection with $l_\sigma=x_1\in (V^*)^\sigma$ and  $l_{\sigma}'=x_2\notin (V^*)^\sigma$. We can check (using a simpler version of the argument in the following example) that $G$ is not a generalized Nakajima group.
\end{example}

\begin{example}\label{example:vsigmatauofdimthree}
    Let $K=\mathbb{F}_p$ and $V = \mathbb{F}_p^4$. The group $G = \langle \sigma, \tau \rangle$ acts on $V^*=K\langle x_1,x_2,x_3,x_4\rangle$ as follows:
 \begin{align*}&\sigma(x_i)=x_i \textnormal{~for~}i=1,2,~\sigma(x_3)=x_3+x_1 \textnormal{~and~}~\sigma(x_4)=x_4+x_2+x_1;\\
  & \tau(x_i)=x_i\textnormal{~for~}i=1,3,~\tau(x_2)=x_2+x_1 \textnormal{~and~}~\tau(x_4)=x_4+x_3.
    \end{align*}
    
\noindent Note that the subspace $V_{\sigma,\tau}=K\langle x_1,x_2+x_1, x_3\rangle$ is of dimension $3$.  Since $(V^*)^G=\langle x_1\rangle$ and $(V^*/(V^*)^G)^G= \langle \overbar{x_2}, \overbar{x_3}\rangle$, the change of basis matrix for any triangulating basis $\mathcal{B}$ will have the shape
    \[
    T = 
    \begin{bmatrix}
    \lambda & \alpha_1 & \beta_1 & \gamma_1 \\
    0 & \alpha_2 & \beta_2 & \gamma_2 \\
    0 & \alpha_3 & \beta_3 & \gamma_3\\
    0 & 0 & 0 & \gamma_4
    \end{bmatrix}
    \]
   with $|T|=\lambda(\alpha_2\beta_3-\beta_2\alpha_3)\gamma_4\neq 0$. 
Any element  $1\neq\sigma^k\tau^l\in G$ is a bi-reflection. The matrix of $\sigma^k\tau^l$ after the change of basis is
   \[  
    \begin{bmatrix}
        1 & \frac{\alpha_2l+\alpha_3k}{\lambda} & \frac{\beta_2l+\beta_3k}{\lambda} & \frac{\gamma_2l+\gamma_3k}{\lambda}+\frac{\gamma_4(k(-\alpha_1\beta_3+\alpha_3\beta_1)+l(\alpha_1\beta_2-\alpha_2\beta_1)+k(l+1)(\alpha_2\beta_3-\alpha_3\beta_2))}{\lambda(\alpha_2\beta_3-\alpha_3\beta_2)}\\
        0 & 1 & 0 &  \frac{(-\beta_2l+\beta_3k)\gamma_4}{\alpha_2\beta_3-\alpha_3\beta_2} \\
        0 & 0 & 1 & \frac{(\alpha_2l-\alpha_3k)\gamma_4}{\alpha_2\beta_3-\alpha_3\beta_2} \\
        0 & 0 & 0 & 1
    \end{bmatrix}.
    \]
Let $\{t_i=\sigma^{k_i}\tau^{l_i}\mid i=1,2\}$, with $k_2l_1-l_2k_1\neq 0$, be a minimal generating set of $G$ contained in $G_1\cup \cdots \cup G_r$. For $G$ to be a generalized Nakajima group, with respect to the basis $\mathcal{B}$ and the sequence $(1,2)$, $(1,3)$, $(1,4)$, $(2,3)$, $(2,4)$, $(1,2,3)$ or $(1,2,4)$,
we need $\alpha_2l_i-\alpha_3k_i=0$ for $i=1,2$ $\implies \alpha_2=\alpha_3=0$; hence  $\alpha_2\beta_3-\alpha_3\beta_2=0$, which is a contradiction. 

If $(3,4)$, $(1,3,4)$ or $(2,3,4)$ were to be the generalized Nakajima sequence, assuming $\sigma^{k_1}\tau^{l_1}\in G_{(3,4)}$, we get $\alpha_2l_1+\alpha_3k_1=0=\beta_2l_1+\beta_3k_1\implies \alpha_2\beta_3-\alpha_3\beta_2=0$, leading to a contradiction. The sequence $(1,2,3,4)$ also does not work for similar reasons. Hence $G$ is not a generalized Nakajima group. For $p=2,3$, we compute using Singular software \cite{Singular} to get $\mathfrak{h}_{G,S}=(x_1, x_2x_3, x_2^p, x_3^p, x_4^{p^2}).$
\end{example}

\section{Transvection group of nilpotence class $\leq 2$}
Let $G\subseteq GL(V)$ and $W\subseteq V^G$ be a subspace. Recall that the {\it Hilbert ideal of $G$ with respect to the subspace $W$} (denoted by $\mathfrak{h}_{G, S, W}$) is the $S$-ideal generated by  $W^\perp S\cap S^G$, where $W^\perp=\mbox{Ker}(V^*\longrightarrow W^*)$ is the subspace of $V^*$ consisting of linear forms that vanish on $W$. Since $W\subseteq V^G$, the symmetric algebra of $W^\perp$ (denoted by $\mbox{Sym}(W^\perp)$) is $G$-stable. Clearly $\mathfrak{h}_{G, ~\mbox{Sym}(W^\perp)}S\subseteq \mathfrak{h}_{G, S, W}$.
  \begin{theorem}
    Let $G \subseteq GL(V)$ be a group of nilpotence class $\leq 2$, generated by $t_{x_i, u_i} (i=1,\ldots,r),$ and $t_{y_j,w_j}(j=1,\ldots,s),$ with $x_i\in (V^*)^G$,  $w_j\in V^G$, for all $i, j$ such that each $y_j$ is moved by at most one $t_{x_i, u_i}$.  Then
    \begin{enumerate}
\item $G$ is a generalized Nakajima group. 
\item If, in addition, each $t_{x_i, u_i}$ moves at most one $y_j$, then $$\mathfrak{h}_{G, S, V^G}=(x_1,\ldots,x_r, \prod_{G}y_1,\ldots,\prod_{G}y_s).$$
\end{enumerate}
\end{theorem}
\begin{proof}
\underline{Proof of $(1)$:} We can assume that set $\{x_1, \ldots, x_{r'}\}$ forms a basis for the subspace of $V^*$ generated by $\{x_1, \ldots, x_r \}$ and the set $\{x_1,\ldots, x_{r'}, y_1,\ldots, y_{s'}\}$ forms a basis for the subspace of $V^*$ generated by $\{x_1,\ldots,x_r,y_1,\ldots,y_s\}$ (with $1\leq r'\leq r, 0\leq s'\leq s$), after rearranging $t_{x_i,u_i}$ and $t_{y_j, w_j}$, if necessary. Extend this set to form a basis of $V^*$, say $\{ x_1, \ldots, x_{r'},y_{1}, \ldots, y_{s'}, z_1, \ldots, z_k \}$. For $1\leq j\leq s'$ and $1\leq l\leq k$, define 
\begin{eqnarray*}
\alpha_{jl}&=&
\begin{cases}
0 & \text{if $y_j$ is not moved by any $t_{x_i, u_i}$}\\
u_{i_j}(z_l)/u_{i_j}(y_j)& \text{if $y_j$ is moved by $t_{x_{i_j}, u_{i_j}}$, and $t_{x_{i_j}, u_{i_j}}$}\\ & \text{does not move $y_{j'}$ for $j'<j$}\\
0 & \text{if $y_j$ is moved by $t_{x_{i_j}, u_{i_j}}$, and $t_{x_{i_j}, u_{i_j}}$}\\ & \text{moves $y_{j'}$ for some $j'<j$}.
\end{cases}\\
\end{eqnarray*} 
For $1\leq l\leq k$, set $z_l' =z_l-\sum_{j=1}^{s'}\alpha_{jl} y_j$. Then $z_l'$ is not moved by $t_{x_{i_j}, u_{i_j}}$ for all $j=1,\ldots,s'$ (here by convention we take $t_{x_{i_j}, u_{i_j}}$ to be identity if $y_j$ is not moved by any $t_{x_{i_j}, u_{i_j}}$). Indeed, let $t_{x_i,u_i}$ move some $y_j$, $1\leq j\leq s'$, and let $j_0$ be the smallest index with $u_i(y_{j_0})\neq 0$. Since $y_{j_0}$ is moved by at most one $t_{x_{i'},u_{i'}}$, we have $i_{j_0}=i$, and hence $\alpha_{j_0l}=u_i(z_l)/u_i(y_{j_0})$. If $j\neq j_0$ and $\alpha_{jl}\neq 0$, then $i_j\neq i$: otherwise $j>j_0$ and $t_{x_{i_j},u_{i_j}}$ moves $y_{j_0}$, so $\alpha_{jl}=0$. Since $y_j$ is moved by no $t_{x_{i'},u_{i'}}$ other than $t_{x_{i_j},u_{i_j}}$, we get $u_i(y_j)=0$. Therefore
$$u_i(z_l')=u_i(z_l)-\alpha_{j_0l}\,u_i(y_{j_0})-\sum_{j\neq j_0}\alpha_{jl}\,u_i(y_j)=0,$$
i.e., $t_{x_i,u_i}(z_l')=z_l'$. We see that $G$ is a generalized Nakajima group with respect to the basis $\mathcal{B}=\{x_1,\ldots,x_{r'},y_{1},\ldots,y_{s'},z_1',\ldots ,z_k'\}$ and the sequence $(r', r'+s', n)$ (the sequence $(r', n)$ if $s'=0$), with $G_{(r',r'+s')}=\langle \{t_{x_{i_j}, u_{i_j}} \mid j=1,\ldots,s'\}\rangle$ and $G_{(r'+s',n)}=\langle\{t_{x_i, u_i}, t_{y_j, w_j}\mid i=1,\ldots,r, j=1,\ldots,s\}\setminus \{t_{x_{i_j}, u_{i_j}}\mid j=1,\ldots,s'\}\rangle$.\\

\noindent \underline{Proof of $(2)$:} Let $\{v_1,\ldots,v_n\}\subseteq V$ be the dual basis of the basis $\mathcal{B}$ of $V^*$. For $1\leq j< n$, denote the subspace $K\langle v_{j+1},\ldots, v_n\rangle$ by $W^{(j)}$. Note that $V^G=W^{(r'+s')}$. Let $A=\langle t_{x_i, u_i}\mid i=1,\ldots,r\rangle\subseteq G$, then $W^{(r')} \subseteq V^A$, and $\mathfrak{h}_{A,S,W^{(r')}}=(x_1,\ldots, x_{r'})S=\mathfrak{h}_{A,\textnormal{\mbox{Sym}}((W^{(r')})^\perp)}S$.
Applying  \cite[Lemma 2.5]{KumminiMondalHilbIdeals2022} for the subgroup $A$ of $G$, we have, for all $0<j\leq s'$,
 $$\mathfrak{h}_{A,S,W^{(j+r')}} = \mathfrak{h}_{A,S,W^{(j+r'-1)}} + (F_{j+r'})$$ for some homogeneous $F_{j+r'} \in (W^{(j+r')})^{\perp}S \cap S^A \setminus (W^{(j+r'-1)})^{\perp}S \cap S^A$ of smallest degree. If $y_{j}$ is not moved by any $t_{x_i,u_i}, i=1,\ldots,r$, we may choose $F_{j+r'}$ to be $y_{j}$.
 
 Now suppose for $0<j\leq s'$, there exists $u_i$ such that $u_i(y_j) \neq 0$. By the additional hypothesis in $(2)$ and the choice of $z_1',\ldots,z_k'$, $t_{x_i,u_i}$ fixes every element of $\mathcal{B}$ other than $y_j$, and $t_{x_i,u_i}(y_j)=y_j+u_i(y_j)x_i$. Let $F_{j+r'}= f_0y_{j}^d + f_1y_{j}^{d-1}+ \cdots + f_{d-1}y_{j} + f_d$ where $f_0,\ldots,f_d\in S$ are homogeneous polynomials in $S$ of appropriate degrees which do not involve $y_{j}$, and $f_0\neq 0$. Since $F_{j+r'}\in (W^{(j+r')})^{\perp}S$, we have $f_d\in (W^{(j+r'-1)})^{\perp}S$.

Note that $y_j$ is a terminal variable for the action of $A$ on $S$, i.e. the subspace $K\langle\{x_1,\ldots,x_{r'}, y_1,\ldots,y_{s'}, z_1',\ldots,z_k'\}\setminus \{y_j\}\rangle$ is a $K[A]$-submodule of $V^*$. Let $\Delta_{j+r'}^{(l)}:S\longrightarrow S$ denote the $l$-th iterative locally finite derivative with respect to the terminal variable $y_j$ (see \cite[Section 2]{ElmerSezer2018} for details). Substituting $u_i(y_j)x_i$ for the variable $t$ in the definition of $\Delta_{j+r'}^{(l)}$, we get
$$t_{x_i,u_i}(F_{j+r'})=\sum_{l\geq 0}\Delta_{j+r'}^{(l)}(F_{j+r'})\big(u_i(y_j)x_i\big)^l.$$
Since $F_{j+r'}$ is $A$-invariant and $\Delta_{j+r'}^{(0)}(F_{j+r'})=F_{j+r'}$, we get $\Delta_{j+r'}^{(1)}(F_{j+r'})=\sum_{m=0}^{d-1}(d-m)f_my_j^{d-m-1}\in x_iS$. As $x_i$ and $f_0,\ldots,f_{d-1}$ do not involve $y_j$, we get $(d-m)f_m\in x_iS$ for $0\leq m\leq d-1$. Hence $f_m\in x_iS\subseteq (W^{(j+r'-1)})^{\perp}S$ whenever $p\nmid d-m$. Since $F_{j+r'}\notin (W^{(j+r'-1)})^{\perp}S$, there is $0\leq m<d$ with $p\mid d-m$ and $f_m\notin (W^{(j+r'-1)})^{\perp}S$; in particular $\deg F_{j+r'}\geq d-m\geq p$. On the other hand, the $A$-orbit product of $y_j$ is an element of $(W^{(j+r')})^{\perp}S \cap S^A \setminus (W^{(j+r'-1)})^{\perp}S \cap S^A$ of degree $p$, so $\deg F_{j+r'}\leq p$ by the definition of $F_{j+r'}$. Since $\deg F_{j+r'}\geq d\geq d-m$, we get $m=0$, $d=p=\deg F_{j+r'}$ and $f_0\in K$. 

Since the $A$-orbit product of $y_j$ has degree $p$, $F_{j+r'}$ can be chosen to be the $A$-orbit product of $y_j$, which will be denoted by $\prod_Ay_j$. It is same as the $G$-orbit product of $y_j$, $\prod_Gy_j$.
 We get $\mathfrak{h}_{A,S,W^{(r'+s')}} = (x_1,\ldots,x_{r'}, \prod_G y_1, \ldots, \prod_{G}y_{s'})S$. Therefore, $\mathfrak{h}_{A,S,W^{(r'+s')}}= \mathfrak{h}_{A,\textnormal{\mbox{Sym}}((W^{(r'+s')})^\perp)}S$, and 
 $$\mathfrak{h}_{G,S,W^{(r'+s')}} \subseteq \mathfrak{h}_{A,S,W^{(r'+s')}} =\mathfrak{h}_{A,\textnormal{\mbox{Sym}}((W^{(r'+s')})^\perp)}S= \mathfrak{h}_{G,\textnormal{\mbox{Sym}}((W^{(r'+s')})^\perp)}S.$$ 
 The last equation follows since the actions of $G$ and $A$ on $\mbox{Sym}((W^{(r'+s')})^\perp)$ are identical. Hence $\mathfrak{h}_{G,S,W^{(r'+s')}}= (x_1,\ldots,x_r)S+(\prod_Gy_1,\ldots,\prod_G y_s)S$.

\end{proof}

\begin{example}\label{example:notgNakNilpotenceClass2}
    Let $K$ be a field of characteristic $p>0$ and let $V= K^3$. Let $a_1\in K^\times$, $a_2\in K\setminus \mathbb{F}_p(a_1)$, $b_1,b_2,c \in K$ and $d\in K^\times$ be such that there is no $\lambda\in K$ with $b_i+\lambda a_i\in d(\mathbb{F}_pa_1+\mathbb{F}_pa_2)$ for $i=1,2$. Let the basis of $V^*$ be $\{x_1,x_2,x_3\}$ and let $\{v_1,v_2,v_3\}$ be the dual basis of $V$. Define the group $G = \langle t_{x_1, a_iv_2+b_iv_3}, t_{cx_1+dx_2,v_3}\mid i=1,2 \rangle$. We denote $t_{x_1, a_iv_2+b_iv_3}$ by $t_i$ for $i=1,2$ and $t_{cx_1+dx_2,v_3}$ by $t_3$.
Elements of $G$ will have any of the following three matrix form with respect to the basis $\{x_1,x_2,x_3\}$:
 \[
 \begin{bmatrix}
    1 & a' & b' \\
    0 & 1 & 0 \\
    0 & 0 & 1
\end{bmatrix},
 \begin{bmatrix}
    1 & 0 & c' \\
    0 & 1 & d' \\
    0 & 0 & 1
\end{bmatrix}
\text{ or }
 \begin{bmatrix}
    1 & a' & b' \\
    0 & 1 & d' \\
    0 & 0 & 1
\end{bmatrix}
 \]
For $i=1,2$, the element $t_i^{-1}t_3^{-1}t_it_3$ is of the first type with $a'=0$ and $b'=da_i$. Elements of the first and second types will be generated by the sets $\{t_1,t_2,t_1^{-1}t_3^{-1}t_1t_3,$ $t_2^{-1}t_3^{-1}t_2t_3\}$ and $\{t_3,t_1^{-1}t_3^{-1}t_1t_3,t_2^{-1}t_3^{-1}t_2t_3\}$, respectively, whereas to generate elements of the third type (we assume both $a'\neq 0$ and $d'\neq 0$) generators from both the sets $\{t_1,t_2\}$ and $\{t_3\}$ will be required. In particular, the elements of the first type are exactly those with $a'=ma_1+na_2$ and $b'=mb_1+nb_2+d(ka_1+la_2)$ for some $k,l,m,n\in \mathbb{F}_p$.

Since any triangulating basis can be obtained by a change of basis matrix of the form 
    \[
    T = 
    \begin{bmatrix}
    \alpha_1 & \alpha_2 & \alpha_3 \\
    0 & \beta_1 & \beta_2 \\
    0 & 0 & \gamma_1
    \end{bmatrix}
    \]
 with $|T|=\alpha_1\beta_1\gamma_1\neq 0$. The matrix of an element of third type under the change of basis is
 \[ T^{-1}\begin{bmatrix}
    1 & a' & b' \\
    0 & 1 & d' \\
    0 & 0 & 1
\end{bmatrix}T= \begin{bmatrix}
    1 & \frac{a'\beta_1}{\alpha_1} & \frac{-d'\alpha_2\gamma_1+b'\beta_1\gamma_1+a'\beta_1\beta_2}{\alpha_1\beta_1}\\
    0 & 1 & \frac{d'\gamma_1}{\beta_1} \\
    0 & 0 & 1
\end{bmatrix}.\]
Since an element of the third type moves the second and the third vector of any triangulating basis and has $\beta=2$, no element of the third type lies in any of the subgroups $G_{(i_{k-1},i_k)}$.
The matrices of an element of the first type and of $t_3$ under a change of basis (via a matrix $T$) will be of the following form    \[
    T^{-1}\begin{bmatrix}
    1 & a' & b' \\
    0 & 1 & 0 \\
    0 & 0 & 1
    \end{bmatrix}T = 
    \begin{bmatrix}
    1 & \frac{a' \beta_1}{\alpha_1} & \frac{a' \beta_2+ b' \gamma_1}{\alpha_1} \\
    0 & 1 & 0 \\
    0 & 0 & 1
    \end{bmatrix}~\text{and~}
    T^{-1}t_3T = 
    \begin{bmatrix}
    1 & 0 & \frac{\gamma_1(-\alpha_2 d+ c\beta_1)}{\alpha_1 \beta_1} \\
    0 & 1 & \frac{d \gamma_1}{\beta_1} \\
    0 & 0 & 1
    \end{bmatrix}.
    \]
 Since $d' \gamma_1 \neq 0$ for every element of the second type with $d'\neq 0$, for $G$ to be a generalized Nakajima group we need $(2,3)$ as a part of the generalized Nakajima sequence.  Since $a' \beta_1 \neq 0$ for every element of the first type with $a'\neq 0$, the only possibility for a sequence is $(1,2,3)$, where $G_{(1,2)}$ is generated by the elements of the first type with $a'\beta_2+b'\gamma_1=0$, and $G_{(2,3)}$ is generated by the elements with $a'=0$. The entry $a'$ (with respect to the basis $\{x_1,x_2,x_3\}$) of a product of elements of $G$ is the sum of the entries $a'$ of the factors, and it equals $a_1$ and $a_2$ for $t_1$ and $t_2$ respectively. Hence $G_{(1,2)}$ must contain elements of the first type with $a'=a_1$ and with $a'=a_2$. Since $a_2\in K\setminus \mathbb{F}_p(a_1)$, the elements $a_1, a_2$ are linearly independent over $\mathbb{F}_p$, so these elements have $b'=b_i+d(k_ia_1+l_ia_2)$ for some $k_i,l_i\in \mathbb{F}_p$, $i=1,2$. Hence $a_i\beta_2+(b_i+d(k_ia_1+l_ia_2))\gamma_1=0$ for $i=1,2$. Since $\gamma_1\neq 0$, $\lambda=\beta_2/\gamma_1$ satisfies $b_i+\lambda a_i\in d(\mathbb{F}_pa_1+\mathbb{F}_pa_2)$ for $i=1,2$, a contradiction. So, this group is not a generalized Nakajima group.
\end{example}

\bibliographystyle{plain}

\begin{thebibliography}{DGPS18}

\bibitem[Bra22]{BraunPolynomialringofInvariants2022}
A. Braun, $p$-groups and the polynomial ring of invariants question, Adv. Math. {\bf 397} (2022), Paper No. 108120, 29 pp.

\bibitem[Bro05]{BroerDirectSummandProperty2005}
A. Broer, The direct summand property in modular invariant theory, Transform. Groups {\bf 10} (2005), no.~1, 5--27.

\bibitem[Bro10]{BroerInvThyAbelianTransvGps2010}
A. Broer, Invariant theory of abelian transvection groups, Canad. Math. Bull. {\bf 53} (2010), no.~3, 404--411.

\bibitem[CW11]{CampbellWehlauModularInvThy11}
H.~E.~A.~E. Campbell and D.~L. Wehlau, {\it Modular invariant theory}, Encyclopaedia of Mathematical Sciences Invariant Theory and Algebraic Transformation Groups, 139 8, Springer, Berlin, 2011.

\bibitem[DK15]{DerksenKemperComputationalInvariantThy2ed2015}
H. Derksen and G. Kemper, {\it Computational invariant theory}, second enlarged edition, 
Encyclopaedia of Mathematical Sciences Invariant Theory and Algebraic Transformation Groups, 130 VIII, Springer, Heidelberg, 2015.
  
\bibitem[ES18]{ElmerSezer2018}
J. Elmer and M. Sezer, Locally finite derivations and modular coinvariants, Q. J. Math. {\bf 69} (2018), no.~3, 1053--1062.

\bibitem[Fle14]{FleischmannUnipotentTransvectionGp2014}
P. Fleischmann, On finite unipotent transvection groups and their invariants, Q. J. Math. {\bf 65} (2014), no.~1, 175--200.

\bibitem[KM22]{KumminiMondalHilbIdeals2022}
M. Kummini and M. Mondal, On Hilbert ideals for a class of $p$-groups in characteristic $p$, Proc. Amer. Math. Soc. {\bf 150} (2022), no.~1, 145--151.

 \bibitem[KM24]{KumminiMondalSWB24}
M. Kummini and M. Mondal, On polynomial invariant rings in modular invariant theory, J. Pure Appl. Algebra {\bf 228} (2024), no.~12, Paper No. 107758, 15 pp.


  
  
  \bibitem[Sage]{sagemath}
{The Sage Developers}.
\newblock {\em {S}ageMath, the {S}age {M}athematics {S}oftware {S}ystem
  ({V}ersion 8.6)}.
\newblock \url {https://www.sagemath.org}, 2019.

\bibitem[Sing]{Singular}
W.~Decker, G.-M. Greuel, G.~Pfister, and H.~Sch\"onemann.
\newblock {\sc Singular} {4-1-1} --- {A} computer algebra system for polynomial
  computations.
\newblock \url{http://www.singular.uni-kl.de}, 2018.
 
\bibitem[SW99]{ShankWehlauTransferModular1999}
R.~J. Shank and D.~L. Wehlau, The transfer in modular invariant theory, J. Pure Appl. Algebra {\bf 142} (1999), no.~1, 63--77.
\end{thebibliography}

\end{document}